\documentclass[11pt,a4paper,reqno,oneside]{amsart}
\usepackage[T1]{fontenc}
\usepackage[utf8]{inputenc}
\usepackage{lmodern}
\usepackage{microtype}
\usepackage[margin=27mm]{geometry}
\usepackage{amsmath,amssymb,amsthm,mathtools}
\usepackage{enumitem}
\usepackage{xcolor}
\usepackage[colorlinks=true,linkcolor=blue!45!black,citecolor=blue!45!black,urlcolor=blue!45!black]{hyperref}
\hypersetup{pdftitle={Cyclicity of the boundary spectrum for positive semigroups},
pdfauthor={Wolfgang Arendt and Matthew J. Colbrook},
pdfsubject={Spectral theory of positive semigroups and resolvent-positive linear relations},
pdfkeywords={positive semigroup, resolvent positivity, linear relation, Banach lattice, boundary spectrum}}
\setlist{itemsep=3pt,topsep=5pt}
\numberwithin{equation}{section}
\newtheorem{theorem}{Theorem}[section]
\newtheorem{lemma}[theorem]{Lemma}
\newtheorem{corollary}[theorem]{Corollary}
\theoremstyle{definition}
\newtheorem{remark}[theorem]{Remark}
\newtheorem{example}[theorem]{Example}
\newcommand{\C}{\mathbb C}
\newcommand{\R}{\mathbb R}
\newcommand{\Z}{\mathbb Z}
\newcommand{\T}{\mathbb T}
\newcommand{\Lp}{\mathcal L}
\newcommand{\Hp}{\C_+}
\newcommand{\rad}{\operatorname{r}}
\newcommand{\re}{\operatorname{Re}}
\newcommand{\norm}[1]{\left\lVert#1\right\rVert}
\newcommand{\abs}[1]{\left\lvert#1\right\rvert}
\newcommand{\one}{\mathbf 1}
\title{Cyclicity of the boundary spectrum for positive semigroups}
\author{Wolfgang Arendt}
\address[W.~Arendt]{Institute of Applied Analysis, Ulm University,
89069 Ulm, Germany}
\email{\href{mailto:wolfgang.arendt@uni-ulm.de}{wolfgang.arendt@uni-ulm.de}}
\author{Matthew J. Colbrook}
\address[M.~J.~Colbrook]{Department of Applied Mathematics and Theoretical Physics,
University of Cambridge, Centre for Mathematical Sciences, Wilberforce Road,
Cambridge CB3~0WA, United Kingdom}
\email{\href{mailto:m.colbrook@damtp.cam.ac.uk}{m.colbrook@damtp.cam.ac.uk}}
\date{16 December 2026}

\begin{document}
\begin{abstract}
Let $A$ generate a positive $C_0$-semigroup on a complex Banach lattice.
Suppose that $\sigma(A)$ is nonempty and let $s(A)$ be its spectral bound.
We prove that the boundary spectrum of $A$ is additively cyclic. If
$s(A)+i\beta\in\sigma(A)$ for some $\beta\in\R$, then
$s(A)+ik\beta\in\sigma(A)$ for every $k\in\Z$. This settles a problem
of Greiner, who proved cyclicity under a resolvent growth condition.
The theorem holds for every resolvent-positive linear relation with nonempty spectrum.
The proof adapts Dobrick's argument for a single positive operator by
forming binomial averages of translates of the resolvent and applying
a spectral maximum principle. The proof was discovered by GPT-6~Astra, and we
provide a human digestion of the argument.
\end{abstract}
\maketitle

\section{Introduction}

The asymptotic behaviour of a positive $C_0$-semigroup is closely related
to the spectrum of its generator near the spectral bound. For an account
of this theory we refer to the second edition of the monograph edited by
Nagel \cite{Nagel}. We are concerned here with the cyclicity of the
boundary spectrum.
As an illustration, consider rotations on $C(\T)$, where
$\T=\R/(2\pi\Z)$. The operators
$(T(t)f)(\theta)=f(\theta+t)$ form a positive group. Its generator
$D=d/d\theta$ has spectrum $i\Z$, with eigenfunction $e^{in\theta}$
at $in$ for each $n\in\Z$. In particular, $i\beta\in\sigma(D)$ implies
$i\beta\Z\subseteq\sigma(D)$.

For an operator $A$ with nonempty spectrum, the spectral bound is
$s(A)=\sup\{\re z:z\in\sigma(A)\}$. If $s(A)$ is finite, the
\emph{boundary spectrum} is
\[
 \sigma_{\mathrm{bnd}}(A):=\sigma(A)\cap(s(A)+i\R).
\]
We say that the boundary spectrum is \emph{additively cyclic} if
$s(A)+i\beta\in\sigma(A)$ implies $s(A)+i\beta\Z\subseteq\sigma(A)$
for every $\beta\in\R$. In 1981, Greiner proved additive cyclicity for
generators of positive $C_0$-semigroups under a growth condition on the
resolvent and left the general case open \cite[pp.~416--417]{Greiner}.
See also \cite[Part~III, \S3.2]{Nagel}. The analogous problem
for the peripheral spectrum of a single positive operator goes back at
least to 1969 \cite[p.~7]{Krieger} and was recently solved by Dobrick
\cite[Theorem~1.2]{Dobrick}.

We adapt Dobrick's argument to solve Greiner's problem. Our result
holds more generally for resolvent-positive linear relations.
A \emph{linear relation} on a complex Banach lattice $E$ is a linear
subspace $A\subseteq E\times E$. The resolvent set $\rho(A)$ consists
of those $z\in\C$ for which the inverse relation $(zI-A)^{-1}$ is a
bounded, everywhere defined, single-valued operator on $E$. Equivalently, $z\in\rho(A)$ if and only if $(x,zx)\in A$ implies
$x=0$ and there is a bounded linear operator $R(z,A)$ on $E$ such that
\[
 z-A=\{(x,zx-y):(x,y)\in A\}
     =\{(R(z,A)y,y):y\in E\}.
\]
The spectrum $\sigma(A)=\C\setminus\rho(A)$, the spectral bound and the
boundary spectrum are then defined as for operators. As in the operator
case \cite[p.~321]{Arendt}, a relation is called \emph{resolvent positive} if
$R(a,A)$ exists and is positive for all sufficiently large real $a$.
Such a relation has closed graph, although its domain need not be dense.
For further spectral properties of linear relations and their role in
semigroup theory, see Arendt, Chalendar and Moletsane \cite{ACM}.

\begin{theorem}\label{thm:main}
Let $E$ be a complex Banach lattice and let $A$ be a resolvent-positive
linear relation on $E$ with nonempty spectrum. Then $s(A)$ is
finite and belongs to $\sigma(A)$. For every $\beta\in\R$,
\begin{equation}\label{cyc:eq:shifted}
 s(A)+i\beta\in\sigma(A)
 \quad\Longrightarrow\quad
 s(A)+ik\beta\in\sigma(A)\quad(k\in\Z).
\end{equation}
\end{theorem}

If $A$ generates a positive $C_0$-semigroup $(T(t))_{t\geq0}$, then
$R(\lambda,A)\geq0$ for all sufficiently large real $\lambda$ by the
Laplace formula
\[
 R(\lambda,A)x=\int_0^\infty e^{-\lambda t}T(t)x\,dt.
\]
Thus Theorem~\ref{thm:main} applies to $A$ whenever $\sigma(A)$ is
nonempty. On real Banach lattices the result follows by
complexification.

For the generator of a $C_0$-semigroup of lattice homomorphisms,
Derndinger \cite[Lemma~2.2 and Theorem~2.4]{Derndinger} proved that both
the point spectrum and the entire spectrum are additively cyclic on every
vertical line. This means, for $\alpha,\beta\in\R$, each of the sets contain
$\alpha+i\beta\Z$ whenever it contains $\alpha+i\beta$. See also
\cite[Part~III, Theorem~3.4.2]{Nagel}.
For a positive $C_0$-semigroup with generator $A$ and $\sigma(A)\ne\varnothing$,
Greiner proved additive cyclicity of the boundary spectrum if
\[
 \sup_{0<\lambda\leq1}\norm{\lambda R(s(A)+\lambda,A)}<\infty
\]
or if $s(A)$ is a pole of the resolvent. More generally, let
$\{0\}=I_0\subseteq\cdots\subseteq I_m=E$ be a finite chain of closed
invariant ideals. It suffices that the generator on each quotient
$I_j/I_{j-1}$, $1\leq j\leq m$, have nonempty spectrum and satisfy
the same estimate with its own spectral bound
\cite[Definition~2.2, Proposition~2.3 and
Theorem~2.4]{Greiner}, \cite[Part~III, Theorem~3.2.10]{Nagel}.

To obtain eigenvectors from approximate eigenvectors, Greiner
\cite[pp.~405, 418]{Greiner} adapts a construction of Lotz \cite[\S2]{Lotz}.
On passing to an ultrapower, the induced operators still satisfy the
resolvent identity but need no longer be injective. Greiner observed
that his proof gives cyclicity for positive pseudo-resolvents under a
growth condition
\cite[Part~III, Remark~3.2.15(a)]{Nagel}. R\"abiger and Wolff
\cite[Definition~2.12 and Proposition~2.13]{RabigerWolff} formulate
this result using the spectral bound of the original pseudo-resolvent
on all the quotients. The resolvent of a linear relation with nonempty
resolvent set is a pseudo-resolvent. Conversely, every pseudo-resolvent
on a nonempty set is the restriction of the resolvent of a unique linear
relation
\cite[Theorem~2.1]{BaskakovChernyshov}, \cite[Proposition~3.4]{ACM}.
For the Hilbert space case, see \cite[Proposition~1.2.9]{BHS}.

Arora \cite[Theorem~4.7]{Arora} proved additive cyclicity of the boundary
spectrum under uniform asymptotic positivity, which entails boundedness
of the rescaled semigroup $(e^{-ts(A)}T(t))_{t\geq0}$.

The discrete-time analogue concerns the peripheral spectrum of a
positive operator. For an irreducible nonnegative matrix with spectral
radius $r>0$, Frobenius \cite[p.~456]{Frobenius} showed in 1912 that the
peripheral eigenvalues are $r$ times the $h$th roots of unity for some
integer $h\geq1$. For a bounded positive operator $T$ of spectral
radius one on a Banach lattice, cyclicity means that
$e^{i\theta}\in\sigma(T)$ implies $e^{ik\theta}\in\sigma(T)$ for
every integer $k$.
Lotz \cite[Theorem~4.7]{Lotz} and, independently,
Krieger \cite[Folgerung~2.2.1(b)]{Krieger} proved cyclicity when
$(a-1)\norm{R(a,T)}$ stays bounded as $a\downarrow1$. Scheffold
\cite[Satz~3.6]{Scheffold} proved it when $\liminf_{n\to\infty}\norm{T^n}<\infty$.
Gl\"uck \cite[Theorem~7.1]{Gluck} obtained both results from a boundedness
condition on weighted averages of powers of $T$.

For $T$ of spectral radius one and
$\lambda\in\sigma(T)$ with $\abs\lambda=1$, Dobrick constructs positive
minorants $S_n$ of the extension of $T$ to a larger Banach lattice,
each of spectral radius one, and an invertible isometry $U$ such that
$\norm{U^{-1}S_nU-\lambda S_n}\to0$. In an ultrapower this gives a
minorant $S$ similar to $\lambda S$
\cite[Propositions~3.4 and~3.5]{Dobrick}.

Let $A$ be a resolvent-positive linear relation with $s(A)=0$ and
$i\beta\in\sigma(A)$ for some $\beta\in\R\setminus\{0\}$.
By Lemma~\ref{cyc:lem:normalization}, $0\in\sigma(A)$. Hence $R(a,A)$
has spectral radius $1/a$ for $a>0$. The spectral value $(a-i\beta)^{-1}$
corresponding to $i\beta$ has strictly smaller modulus.
At $1+i\beta$ the resolvent has peripheral spectral value $1$.
More generally, by \eqref{eq:resmapping},
\begin{equation}\label{eq:harmonic-target}
 i\eta\in\sigma(A)
 \quad\Longleftrightarrow\quad
 1\in\sigma(R(1+i\eta,A))\qquad(\eta\in\R).
\end{equation}
It suffices to prove that $1\in\sigma(R(1+ik\beta,A))$ for each
$k\in\Z$. On a larger Banach lattice let $R(z)$ denote the operator
induced by $R(z,A)$. We form binomial averages $F_n(z)$ of conjugates
of $R(z+ij\beta)$. A Fourier series with positive operator coefficients
gives estimates for both $F_n(z)$ and $R(z)-F_n(z)$
(Lemma~\ref{lem:filter}). Dobrick's argument then gives $1\in\sigma(F_n(1))$.
For fixed $k$, the $\ell^1$ distance between the binomial weights and
their translate by $k$ tends to zero. Hence $F_n(1+ik\beta)$ differs by
$o(1)$ in norm from an operator similar to $F_n(1)$. In
Section~\ref{sec:cyclicity} we use the spectral maximum principle to add
$R(1+ik\beta)-F_n(1+ik\beta)$ to this operator while retaining the
spectral value $1$. The sum converges in norm to $R(1+ik\beta)$, so
$1\in\sigma(R(1+ik\beta))\subseteq\sigma(R(1+ik\beta,A))$.

The results of this paper have also been formally verified in Lean \cite{ArendtColbrookLean}.

\medskip
\noindent\textbf{AI declaration}\quad
The proof was found by GPT-6~Astra after a sequence of simple prompts.
We then wrote the paper after discussing the proof further
with ChatGPT~6 to understand the underlying mechanisms. We then used GPT-6.2~Astra to provide a Lean formalization, whose statements we thoroughly checked for correct translation.

\section{Estimates for the resolvent and its translates}\label{sec:prelim}

\subsection{Reduction to the imaginary axis}

We first show that $R(a,A)$ is positive for every $a>s(A)$ and that
$s(A)\in\sigma(A)$ when $\sigma(A)$ is nonempty. Both assertions are
known for the maximal extensions of positive pseudo-resolvents
\cite[Proposition~2.11]{RabigerWolff}.
For resolvent-positive operators on ordered Banach spaces the first holds
in general, and the second when the cone is generating and normal
\cite[Proposition~2.1(a),(c)]{GluckMironchenko2025}.

Let $A$ be a linear relation, $w\in\rho(A)$ and $z\in\C$. Then
\begin{equation}\label{eq:resfact}
 z\in\rho(A)\quad\Longleftrightarrow\quad
 I+(z-w)R(w,A)\text{ is invertible}.
\end{equation}
In that case
\[
 R(z,A)=R(w,A)[I+(z-w)R(w,A)]^{-1}.
\]
Indeed, $v=wx-y$ determines $(x,y)\in A$ by $x=R(w,A)v$ and $y=wx-v$.
Thus $zx-y=[I+(z-w)R(w,A)]v$. If $z\in\rho(A)$, the inverse change of
parameter is $I+(w-z)R(z,A)$. Conversely, if $I+(z-w)R(w,A)$ is invertible,
solving for $v$ and substituting in $x=R(w,A)v$ gives the stated formula
for the inverse of $zI-A$.
In particular, resolvent values commute and satisfy
\begin{equation}\label{eq:resid}
 R(z,A)-R(w,A)=(w-z)R(z,A)R(w,A)\qquad(z,w\in\rho(A)).
\end{equation}
Taking $z=w-\mu^{-1}$ in \eqref{eq:resfact} also gives
\begin{equation}\label{eq:resmapping}
 \mu\in\sigma(R(w,A))
 \quad\Longleftrightarrow\quad
 w-\mu^{-1}\in\sigma(A)
 \qquad(w\in\rho(A),\ \mu\ne0).
\end{equation}

Let $\Hp=\{z\in\C:\re z>0\}$ and let $\rad(S)$ denote the spectral
radius of a bounded operator $S$. We claim that $\Hp\subseteq\rho(A)$
whenever
\begin{equation}\label{eq:assumptions}
 (0,\infty)\subseteq\rho(A),\qquad R(a,A)\geq0\quad(a>0).
\end{equation}
Fix $a>0$. If $r=\rad(R(a,A))>1/a$, positivity gives
$r\in\sigma(R(a,A))$ \cite[Proposition~V.4.1, p.~323]{Schaefer}. Then
\eqref{eq:resmapping} would give $a-1/r\in\sigma(A)$, although
$a-1/r>0$. Hence
\begin{equation}\label{eq:radiusbound}
 \rad(R(a,A))\leq 1/a\qquad(a>0).
\end{equation}
If $0\in\sigma(A)$, then $1/a\in\sigma(R(a,A))$ by
\eqref{eq:resmapping}, so equality holds in \eqref{eq:radiusbound}.
For every $z\in\Hp$ we can choose $a>\abs z^2/(2\re z)$, so that
$\abs{a-z}<a$. Then $\rad((a-z)R(a,A))<1$, so $I-(a-z)R(a,A)$ is
invertible by the Neumann series. By \eqref{eq:resfact}, $z\in\rho(A)$.
Thus \eqref{eq:assumptions} implies $\Hp\subseteq\rho(A)$.

\begin{lemma}[Positivity above the spectral bound]\label{cyc:lem:normalization}
Let $A$ be a resolvent-positive linear relation on a complex Banach
lattice with $\sigma(A)\ne\varnothing$. Then $s(A)$ is finite,
$s(A)\in\sigma(A)$, and $A-s(A)I$ satisfies
\eqref{eq:assumptions}.
\end{lemma}

\begin{proof}
Choose $a\in\R$ so large that $R(\lambda,A)$ exists and is positive
for every real $\lambda\geq a$. By \eqref{eq:resmapping}, the spectrum
of $Q:=R(a,A)$ contains a nonzero point. Hence $r:=\rad(Q)>0$.
Positivity gives $r\in\sigma(Q)$, so $b:=a-1/r\in\sigma(A)$
by \eqref{eq:resmapping}.
For $b<\lambda<a$ we have $(a-\lambda)r<1$, whence
\[
 R(\lambda,A)=Q[I-(a-\lambda)Q]^{-1}
             =\sum_{n=0}^\infty(a-\lambda)^nQ^{n+1}\geq0.
\]
Consequently $A-bI$ satisfies \eqref{eq:assumptions} and
$\Hp\subseteq\rho(A-bI)$. Since $b\in\sigma(A)$, we have $s(A)=b$.
\end{proof}

By Lemma~\ref{cyc:lem:normalization} and the identity
$\sigma(A-s(A)I)=\sigma(A)-s(A)$, it suffices to prove
\begin{equation}\label{eq:claim}
 i\beta\in\sigma(A)
 \quad\Longrightarrow\quad
 ik\beta\in\sigma(A)\quad(k\in\Z)
\end{equation}
under \eqref{eq:assumptions}, which we assume for the remainder of the
proof. The case $\beta=0$ is immediate, so fix
$\beta\in\R\setminus\{0\}$ with $i\beta\in\sigma(A)$.

\subsection{A common eigenvector for the resolvents}

Let $z_k=1+ik\beta$ for $k\in\Z$. By \eqref{eq:harmonic-target},
$1\in\sigma(R(z_1,A))$. For $t>1$, the point $z_1-t^{-1}$ lies in $\Hp$,
so $t\in\rho(R(z_1,A))$ by \eqref{eq:resmapping}. Thus $1$ belongs
to the topological boundary of $\sigma(R(z_1,A))$ and is an approximate
eigenvalue. Choose unit vectors $h_\ell\in E$ such that
$(R(z_1,A)-I)h_\ell\to0$.

Lotz's construction \cite[\S2]{Lotz} realises this approximate eigenvalue
as an eigenvalue on $E_\infty=\ell^\infty(E)/c_0(E)$. As in Dobrick's
proof of Theorem~1.2 \cite{Dobrick}, we pass to the bidual
$X=E_\infty''$, a Dedekind complete Banach lattice.
Let $\Lp(E)$ denote the algebra of bounded operators on $E$.
Each $S\in\Lp(E)$ acts coordinatewise on $E_\infty$.
Taking the bidual of this action gives a unital, contractive algebra
homomorphism $\Phi:\Lp(E)\to\Lp(X)$ that preserves positivity and
commutes with complex conjugation. Here $\overline S x=\overline{S\bar x}$
for an operator on a complex Banach lattice. For $z\in\Hp$ let
$R(z)=\Phi(R(z,A))$. The resolvent identity
\eqref{eq:resid} carries over to $X$. Since $R(a,A)$ is real for
$a>0$, the formula following \eqref{eq:resfact} with $w=a$ gives
$R(\bar z)=\overline{R(z)}$.
Since $\Phi$ preserves inverses,
$\sigma(R(z))\subseteq\sigma(R(z,A))$. In particular,
\eqref{eq:radiusbound} holds on $X$, and by \eqref{eq:harmonic-target}
it suffices to find $1\in\sigma(R(z_k))$ on $X$ for every $k$.

Let $h\in X$ be the canonical image of the class of $(h_\ell)$ in
$E_\infty$. The quotient norm gives $\norm h=\limsup_\ell\norm{h_\ell}=1$,
and $(R(z_1,A)h_\ell-h_\ell)_\ell\in c_0(E)$ gives $R(z_1)h=h$.
Substituting in \eqref{eq:resid} yields
\begin{equation}\label{eq:eigen}
 R(z)h=(z-i\beta)^{-1}h\qquad(z\in\Hp).
\end{equation}
Since $X$ is Dedekind complete, there is a torsion operator $U$ on $X$
taking $u:=\abs h$ to $h$ \cite[Propositions~A.4 and~A.3(i)]{Dobrick}.
Thus $U$ is complex linear and invertible, with
\begin{equation}\label{eq:torsion}
 Uu=h,\qquad \abs{Ux}=\abs x\quad(x\in X),\qquad U^{-1}=\overline U.
\end{equation}
In particular $U$ and $U^{-1}$ are isometries, and $U^{-1}u=\bar h$. In fact, in the terminology of Banach lattices, $U$ belongs to the
centre $Z(X)$ of $X$, with $\abs{U}=I$ and $Uu=h$
\cite[Part~III, \S1.9]{Nagel}.

\subsection{Order estimates for the resolvent averages}\label{sec:filter}

Since $Uu=h$ and $U^{-1}u=\bar h$, \eqref{eq:eigen} and its conjugate give
\begin{equation}\label{eq:aligned}
 U^{-1}R(z+i\beta)Uu=U R(z-i\beta)U^{-1}u=z^{-1}u
 \qquad(z\in\Hp).
\end{equation}
Dobrick averages conjugates of scalar multiples of a positive operator
\cite[proof of Proposition~3.4]{Dobrick}. Here we average conjugates of
the resolvent at the points $z+ij\beta$. For $n\geq0$ and $j\in\Z$ let
\[
 p_{n,j}=
 \begin{cases}
 4^{-n}\binom{2n}{n+j},&\abs j\leq n,\\
 0,&\abs j>n.
 \end{cases}
\]
The corresponding averages are
\begin{equation}\label{eq:Fn}
 F_n(z)=\sum_{j\in\Z}p_{n,j}U^{-j}R(z+ij\beta)U^j,
 \qquad z\in\Hp.
\end{equation}
In particular, $F_0(z)=R(z)$.

\begin{lemma}\label{lem:filter}
Let $n\geq0$ be an integer and let $z=\lambda+i\eta$, where
$\lambda>0$ and $\eta\in\R$. Then
\begin{align}
 0&\leq F_{n+1}(\lambda)\leq F_n(\lambda)\leq R(\lambda),
 \label{eq:filterorder}\\
 R(\lambda)-F_n(\lambda)
 &\leq n\bigl(R(\lambda)-F_1(\lambda)\bigr).
 \label{eq:filtertel}
\end{align}
For every $x\in X$,
\begin{align}
 \abs{F_n(z)x}&\leq F_n(\lambda)\abs x,
 \label{eq:filtermod}\\
 \abs{(R(z)-F_n(z))x}
 &\leq\bigl(R(\lambda)-F_n(\lambda)\bigr)\abs x.
 \label{eq:complementmod}
\end{align}
\end{lemma}

\begin{proof}
Fix $\lambda>0$. For $a>0$ let $Q=R(\lambda+a)$ and
$C_{a,m}=Q(aQ)^m$ for $m\geq0$. The coefficients $C_{a,m}$ are positive.
Since $\rad(aQ)\leq a/(\lambda+a)<1$ by \eqref{eq:radiusbound},
$\sum_m\norm{C_{a,m}}<\infty$. The Neumann series for
$Q[I-ae^{-i\eta/a}Q]^{-1}$ and the formula following \eqref{eq:resfact} give
\begin{equation}\label{eq:discreteformula}
 G_a(\eta):=\sum_{m=0}^\infty e^{-i\eta m/a}C_{a,m}
 =R\bigl(\lambda+a(1-e^{-i\eta/a})\bigr)
 \longrightarrow R(\lambda+i\eta)\qquad(a\to\infty).
\end{equation}
The resolvent parameter on the right has real part at least $\lambda$
and tends to $\lambda+i\eta$, so the convergence is in norm.
In particular, $G_a(0)=R(\lambda)$ for every $a$.

In the $m$th term of the series, translation of $\eta$ by $\beta$
introduces the factor $e^{-i\beta m/a}$. For $t=m/a$, the average
with weights $p_{1,j}$ therefore acts on the coefficient $C=C_{a,m}$ by
\[
 P_t C=\tfrac14\bigl(2C+e^{-i\beta t}U^{-1}CU
                          +e^{i\beta t}UCU^{-1}\bigr).
\]
For $C\geq0$ and $x\geq0$, the last two summands applied to $x$ are
complex conjugates because $\overline U=U^{-1}$ and $C$ is real.
Each has modulus $\abs{U^{-1}CUx}=\abs{CUx}\leq C\abs{Ux}=Cx$.
Hence $0\leq P_t C\leq C$ for every $C\geq0$. Iteration gives
$0\leq P_t^{n+1}C\leq P_t^n C\leq C$, and telescoping gives
\[
 C-P_t^n C=\sum_{j=0}^{n-1}P_t^j(C-P_t C)\leq n(C-P_t C).
\]

The map $\Psi\colon\Lp(X)\to\Lp(X)$ given by
$C\mapsto e^{-i\beta t}U^{-1}CU$ has inverse
$C\mapsto e^{i\beta t}UCU^{-1}$. Thus
\[
 P_t=\tfrac14\bigl(2I+\Psi+\Psi^{-1}\bigr)
    =\tfrac14\Psi^{-1}(I+\Psi)^2.
\]
Expanding the $n$th power of $P_t$
gives $P_t^n C=\sum_j p_{n,j}e^{-ij\beta t}U^{-j}CU^j$. Thus the
corresponding average of $G_a$ is
\[
 H_{a,n}(\eta):=\sum_j p_{n,j}U^{-j}G_a(\eta+j\beta)U^j
 =\sum_{m=0}^{\infty}e^{-i\eta m/a}P_{m/a}^n C_{a,m}.
\]
Since $0\leq P_{m/a}^n C_{a,m}\leq C_{a,m}$, the series for both
$H_{a,n}$ and $G_a-H_{a,n}$ have positive coefficients. Summing the
order inequalities at $\eta=0$ gives \eqref{eq:filterorder} and
\eqref{eq:filtertel} with $H_{a,j}(0)$ in place of $F_j(\lambda)$.
For either series $K$, the lattice triangle inequality gives
$\abs{K(\eta)x}\leq K(0)\abs x$. The sum defining $H_{a,n}$ has only
finitely many indices $j$, so \eqref{eq:discreteformula} yields
$H_{a,n}(\eta)\to F_n(\lambda+i\eta)$ in norm. Letting $a\to\infty$
gives \eqref{eq:filterorder}--\eqref{eq:complementmod}.
\end{proof}

\section{Proof of additive cyclicity}\label{sec:cyclicity}

For a holomorphic family on a connected open set, the peripheral spectrum
is constant if the spectral radius attains its maximum
\cite[Theorem~3.4.11, p.~54]{Aupetit}. We use the following special case,
as in \cite[Proposition~2.2]{Dobrick}.

\begin{lemma}[Spectral maximum principle]\label{lem:rigidity}
Let $\mathcal B$ be a complex unital Banach algebra, let $\Omega\subseteq\C$
be connected and open, and let $H:\Omega\to\mathcal B$ be holomorphic.
Suppose that $\rad(H(w))\leq1$ for every $w\in\Omega$.
If $1\in\sigma(H(w_0))$ for some $w_0\in\Omega$, then
$1\in\sigma(H(w))$ for every $w\in\Omega$.
\end{lemma}

\begin{proof}
Let $I$ denote the unit of $\mathcal B$ and set $G=(I+H)/2$.
By spectral mapping, $\rad(G(w))\leq1$, with equality precisely when
$1\in\sigma(H(w))$. Indeed, $1$ is the only point $\zeta$ of the closed
unit disc for which $\abs{1+\zeta}=2$. By Vesentini's theorem
\cite{Vesentini}, $w\mapsto\log\rad(G(w))$ is subharmonic, with
$\log 0=-\infty$. It attains its maximum of zero at $w_0$ and hence
vanishes on $\Omega$.
\end{proof}

Dobrick applies this principle to $S+w(T-S)$ in his spectral domination
theorem \cite[Theorem~2.3]{Dobrick}. For the resolvent averages of
Lemma~\ref{lem:filter}, we apply the principle to $B+wC$ under separate
modulus bounds on $B$ and $C$. Suppose $B,C,S,T\in\Lp(X)$ satisfy $0\leq S\leq T$,
$\rad(T)\leq1$, and
\[
 \abs{Bx}\leq S\abs x,\qquad \abs{Cx}\leq(T-S)\abs x\qquad(x\in X).
\]
For $\abs w\leq1$, iteration of $\abs{(B+wC)x}\leq T\abs x$ gives
$\norm{(B+wC)^j}\leq\norm{T^j}$, so $\rad(B+wC)\leq1$. By
Lemma~\ref{lem:rigidity}, if $1\in\sigma(B+w_0 C)$ at one point
$\abs{w_0}<1$, then
\begin{equation}\label{eq:pencil}
 1\in\sigma(B+wC)\qquad(\abs w\leq1).
\end{equation}
The assertion on the unit circle follows by norm continuity and
openness of the invertible operators.

\subsection{The spectral radius of the averages}\label{sec:critical}

Let $T=R(1)$. By \eqref{eq:radiusbound}, $\rad(T)\leq1$.
We adapt Dobrick's interpolation argument
\cite[proof of Proposition~3.4]{Dobrick} to prove that
\begin{equation}\label{eq:critical}
 1\in\sigma(F_n(1)),\qquad \rad(F_n(1))=1\qquad(n\geq1).
\end{equation}
The case $n=0$ of \eqref{eq:filtermod} gives
$u=\abs{R(z_1)h}\leq Tu$. By \eqref{eq:aligned} at $z=1$, each of
the shifts $j=\pm1$ contributes $u/4$ to the first average. Hence
\[
 F_1(1)u=\tfrac12(Tu+u)\geq u.
\]
For $n\geq1$ let $S=F_n(1)$. By \eqref{eq:filtertel},
$(T-S)/n\leq T-F_1(1)$. Hence
\[
 M_n:=T-\tfrac1n(T-S)=S+(1-1/n)(T-S)
\]
satisfies $F_1(1)\leq M_n\leq T$. In particular, $M_n^j u\geq u$ for
every $j\geq1$, so $\norm{M_n^j}\geq1$ and $\rad(M_n)\geq1$.
The reverse inequality follows from $M_n\leq T$. Since $M_n$ is positive,
$1\in\sigma(M_n)$. Applying \eqref{eq:pencil} with $B=S$, $C=T-S$,
and $w_0=1-1/n$ now gives $1\in\sigma(S)$ at $w=0$.
Since $0\leq S\leq T$, this proves \eqref{eq:critical}.

\subsection{Integer multiples on the imaginary axis}\label{sec:limit}

Fix $k\in\Z$. For $n\geq1$ let
\[
 B_n=U^k F_n(1)U^{-k},\qquad C_n=R(z_k)-F_n(z_k).
\]
Each $B_n$ is similar to $F_n(1)$, so $1\in\sigma(B_n)$ by
\eqref{eq:critical}. Since $U$ and $U^{-1}$ preserve moduli,
\eqref{eq:filtermod} and \eqref{eq:complementmod} give
\[
 \abs{B_nx}\leq F_n(1)\abs x,\qquad
 \abs{C_nx}\leq(T-F_n(1))\abs x.
\]
Taking $S=F_n(1)$ and $w_0=0$ in \eqref{eq:pencil} gives
$1\in\sigma(B_n+C_n)$ at $w=1$.

It remains to show that $B_n+C_n\to R(z_k)$ in norm. By
\eqref{eq:Fn}, a change of index gives
\[
 B_n-F_n(z_k)=\sum_{j\in\Z}(p_{n,j+k}-p_{n,j})\,
                 U^{-j}R(z_k+ij\beta)U^j.
\]
By \eqref{eq:filtermod} with $n=0$, the resolvent values in this sum have
norm at most $\norm T$. As in Dobrick's proof of Proposition~3.4
\cite[p.~7]{Dobrick}, symmetry and unimodality give
$\sum_j\abs{p_{n,j+1}-p_{n,j}}=2p_{n,0}$. Telescoping over $\abs k$
unit shifts yields
\[
 \norm{B_n+C_n-R(z_k)}
 \leq \norm T\sum_{j\in\Z}\abs{p_{n,j+k}-p_{n,j}}
 \leq 2\abs k\,p_{n,0}\norm T\longrightarrow0,
\]
since $p_{n,0}\sim(\pi n)^{-1/2}$.

The noninvertible operators $I-B_n-C_n$ thus converge in norm to
$I-R(z_k)$. Hence $1\in\sigma(R(z_k))\subseteq\sigma(R(z_k,A))$,
and \eqref{eq:harmonic-target} gives $ik\beta\in\sigma(A)$. This proves
\eqref{eq:claim} and hence Theorem~\ref{thm:main}. \qed

\section{Consequences and examples}\label{cyc:sec:consequences}

Let $A$ satisfy the hypotheses of Theorem~\ref{thm:main}. Its boundary
spectrum is $\sigma_{\mathrm{bnd}}(A)=s(A)+i\Gamma_A$, where
\[
 \Gamma_A:=\{\beta\in\R:s(A)+i\beta\in\sigma(A)\}.
\]

\begin{corollary}\label{cyc:cor:geometry}
The set $\Gamma_A$ is closed, contains zero, and satisfies
$k\Gamma_A\subseteq\Gamma_A$ for every $k\in\Z$.
\begin{enumerate}[label=\textup{(\roman*)}]
\item $\Gamma_A$ is bounded if and only if $\Gamma_A=\{0\}$.
\item If zero is an accumulation point of $\Gamma_A$, then $\Gamma_A=\R$
and $\sigma_{\mathrm{bnd}}(A)=s(A)+i\R$.
\end{enumerate}
\end{corollary}

\begin{proof}
Closedness follows from that of $\sigma(A)$. Theorem~\ref{thm:main}
gives $0\in\Gamma_A$ and $k\Gamma_A\subseteq\Gamma_A$ for every integer $k$.
If $\beta\neq0$ belongs to $\Gamma_A$, the points $k\beta$, $k\in\Z$,
are unbounded. This proves (i).

For (ii), choose nonzero $\beta_n\in\Gamma_A$ with $\beta_n\to0$.
Fix $x\in\R$, and choose an integer $k_n$ nearest to $x/\beta_n$.
Then $k_n\beta_n\in\Gamma_A$ and
$\abs{k_n\beta_n-x}\leq\abs{\beta_n}/2\to0$. Closedness gives $x\in\Gamma_A$.
\end{proof}

Conversely, let $\Gamma\subseteq\R$ be nonempty and closed, with
$k\Gamma\subseteq\Gamma$ for every $k\in\Z$. Applied to $i\Gamma$,
Derndinger's realisation theorem \cite[Satz~2.6]{Derndinger} gives a
$C_0$-semigroup of lattice homomorphisms whose generator $A$ has spectrum
$i\Gamma$. Thus every such $\Gamma$ occurs as $\Gamma_A$. Greiner
gives an explicit construction using rotations
\cite[Part~II, Example~3.2.6(f)]{Nagel}. For the particular case
$\Gamma=\{0\}\cup(-\infty,-1]\cup[1,\infty)$, see
\cite[Part~II, Example~3.2.6(e)]{Nagel}. Here zero is the only isolated
point of $\Gamma$. Gl\"uck \cite[Theorem~3.2]{GluckIrreducible} realised
$i\Gamma$ as the boundary spectrum of the generator of an irreducible
stochastic $C_0$-semigroup on an $L^1$-space.

\begin{remark}[Bounded generators and matrices]\label{cyc:rem:bounded}
Let $A\in\Lp(E)$ be resolvent positive, with $E\neq\{0\}$. Its spectrum
is nonempty and compact. Corollary~\ref{cyc:cor:geometry}(i) therefore gives
\[
 \sigma_{\mathrm{bnd}}(A)=\{s(A)\}.
\]
By spectral mapping, $e^{ts(A)}$ is the only peripheral spectral point
of $e^{tA}$ for each $t>0$. This applies, in particular, to a real matrix
$A$ with nonnegative off-diagonal entries. For large $c$ the matrix $A+cI$
is entrywise nonnegative, so $e^{tA}=e^{-ct}e^{t(A+cI)}\geq0$ for $t\geq0$.

The spectral bound can still be an accumulation point of $\sigma(A)$.
For example, the multiplication operator $(Af)(x)=-xf(x)$ on $C[0,1]$
has spectrum $[-1,0]$.
\end{remark}

The set $\Gamma_A$ need not be closed under addition. Consider again the
generator $D$ of rotations on $C(\T)$.
For $z\notin i\Z$, solving $zu-u'=f$ with the periodicity condition gives
\begin{equation}\label{eq:rotation-resolvent}
 (R(z,D)f)(\theta)=\frac{1}{1-e^{-2\pi z}}
   \int_0^{2\pi} e^{-zt}f(\theta+t)\,dt.
\end{equation}
Together with the eigenfunctions $e^{in\theta}$, this gives
$\sigma(D)=i\Z$. For $A=D\oplus\sqrt{2}\,D$ on $C(\T)\oplus C(\T)$
we therefore have $\Gamma_A=\Z\cup\sqrt{2}\,\Z$. In particular,
$1,\sqrt{2}\in\Gamma_A$ but $1+\sqrt{2}\notin\Gamma_A$.

Every spectral point in this example is an eigenvalue. For the generator
$A$ of Gl\"uck's Markov semigroup \cite[Example~8.2]{Gluck}, $i$ is an
eigenvalue and the eigenspace at $2i$ is trivial. Contractivity gives
$s(A)\leq0$, and the eigenvalue $i$ gives equality. Thus the boundary
point spectrum need not be additively cyclic, even for a Markov semigroup.
The next example has boundary spectrum $i\Z$ and empty point spectrum.

\begin{example}[Rotations with a Volterra perturbation]\label{ex:volterra}
On $C(\T\times[0,1])$, let $D_\theta$ generate rotations in $\theta$
and let $V$ act in the second variable by the Volterra operator
$(Jg)(x)=\int_0^x g(y)\,dy$ on $C[0,1]$. Since $V\geq0$ commutes with
rotations, $A=D_\theta+V$ on the domain of $D_\theta$ generates the
positive semigroup $e^{tV}e^{tD_\theta}$. Iterated integration gives
$\norm{V^m}=\norm{J^m}=1/m!$. Formula~\eqref{eq:rotation-resolvent}
holds for $C[0,1]$-valued functions of $\theta$, so $Q=R(z,D_\theta)$
exists for $z\notin i\Z$ and commutes with $V$. The bound
$\norm{(VQ)^m}\leq\norm Q^m/m!$ gives
\[
 R(z,A)=Q(I-VQ)^{-1}=\sum_{m=0}^\infty Q^{m+1}V^m.
\]
For real $z>0$ the rotation resolvent is positive, hence so is $R(z,A)$.

For $e_n(\theta,x)=e^{in\theta}$, one has $Qe_n=(z-in)^{-1}e_n$ and
$V^m e_n=(x^m/m!)e_n$. Summing the series gives
\[
 (R(z,A)e_n)(\theta,x)=\frac{e^{in\theta}}{z-in}
       \exp\!\left(\frac{x}{z-in}\right).
\]
Evaluation at $(0,1)$ is continuous, and the resulting scalar function
$(z-in)^{-1}\exp(1/(z-in))$ has an essential singularity at $in$.
It follows that $\sigma(A)=i\Z$ and that the resolvent has an essential
singularity at each point of $i\Z$.
For $f\in\ker(inI-A)$, the $k$th Fourier coefficient in $\theta$
satisfies $J\widehat f_k=i(n-k)\widehat f_k$. Quasinilpotence of $J$ forces
$\widehat f_k=0$ for $k\ne n$, and injectivity gives $\widehat f_n=0$.
Uniqueness of Fourier coefficients gives $f=0$, so $A$ has no eigenvalues.

Since $R(\lambda,A)$ is positive for $\lambda>0$, its norm on
$C(\T\times[0,1])$ is $\norm{R(\lambda,A)\one}$. Taking $n=0$ in the
formula for $R(z,A)e_n$ gives
\[
 \norm{\lambda R(\lambda,A)}
 =\max_{0\leq x\leq1}e^{x/\lambda}=e^{1/\lambda}\qquad(\lambda>0).
\]
In particular, the growth condition $\sup_{0<\lambda\leq1}
\norm{\lambda R(\lambda,A)}<\infty$ fails.
\end{example}

We conclude with an application to the asymptotic behaviour of positive
semigroups.

\begin{theorem}\label{thm:asymptotics}
Let $A$ generate a positive $C_0$-semigroup $(T(t))_{t\geq0}$ on a complex
Banach lattice $E$. Suppose that $s(A)=0$ and that, for some $t_0>0$,
\[
 \lim_{h\downarrow0}\norm{T(t_0+h)-T(t_0)}=0.
\]
Then $\sigma(A)\cap i\R=\{0\}$. If $0$ is an isolated point of $\sigma(A)$,
there are closed invariant subspaces $E_1$ and $E_2$ such that
$E=E_1\oplus E_2$ and
\[
 \norm{T(t)|_{E_1}}\leq Me^{-\varepsilon t}\qquad(t\geq0)
\]
for some $M\geq1$ and $\varepsilon>0$. The generator $A_2$ of the
restriction to $E_2$ satisfies $\sigma(A_2)=\{0\}$.
\end{theorem}

\begin{proof}
For $t\geq s\geq t_0$,
\[
 T(t)-T(s)=T(s-t_0)\bigl(T(t_0+t-s)-T(t_0)\bigr).
\]
Local boundedness of the semigroup therefore gives norm continuity for
$t>t_0$. It follows that
\[
 K:=\{z\in\sigma(A):\re z\geq-1\}
\]
is bounded \cite[Part~I, Theorem~2.1.20]{Nagel}. Since
$\sigma(A)\cap i\R\subseteq K$, Corollary~\ref{cyc:cor:geometry}(i)
gives $\sigma(A)\cap i\R=\{0\}$.

Suppose now that $0$ is isolated in $\sigma(A)$. If $\sigma(A)=\{0\}$,
take $E_1=\{0\}$ and $E_2=E$. Otherwise, since $K\setminus\{0\}$ is a
compact subset of the open left half-plane, there exists
$\delta\in(0,1]$ such that
\[
 \re z\leq-\delta\qquad(z\in\sigma(A)\setminus\{0\}).
\]
Let $P$ be the spectral projection of $A$ at $0$. Since each $T(t)$
commutes with the resolvent of $A$, it commutes with $P$. Thus
$E_1=\ker P$ and $E_2=PE$ are invariant. The generators $A_1$ and $A_2$
of the restrictions have spectra
\[
 \sigma(A_1)=\sigma(A)\setminus\{0\},\qquad \sigma(A_2)=\{0\}
\]
by the spectral decomposition theorem
\cite[Proposition~IV.1.16]{EngelNagel}. The restriction to $E_1$ is
eventually norm continuous, so its growth bound equals $s(A_1)$
\cite[Corollary~IV.3.11]{EngelNagel}. Since $s(A_1)\leq-\delta$,
the estimate follows for any $0<\varepsilon<\delta$.
\end{proof}

\end{document}